\documentclass[11pt,oneside,reqno]{amsart}
\usepackage[letterpaper,hmargin=1.10in,vmargin=1.05in,headheight=15pt]{geometry}
\usepackage{amsmath,amssymb,amsthm,microtype,xcolor}
\definecolor{ink}{HTML}{154E65}
\usepackage[colorlinks=true,linkcolor=ink,citecolor=ink,urlcolor=ink,
  pdftitle={Exponential growth of Bass numbers over local rings},pdfauthor={Justin Lyle}]{hyperref}
\newtheorem{mainthm}{Theorem}

\newtheorem{theorem}{Theorem}[section]
\newtheorem{lemma}[theorem]{Lemma}
\newtheorem{corollary}[theorem]{Corollary}
\theoremstyle{definition}

\newtheorem{example}[theorem]{Example}
\newtheorem{remark}[theorem]{Remark}
\numberwithin{equation}{section}
\DeclareMathOperator{\Ext}{Ext}
\DeclareMathOperator{\Hom}{Hom}
\DeclareMathOperator{\Tor}{Tor}
\DeclareMathOperator{\coker}{coker}
\DeclareMathOperator{\curv}{curv}
\DeclareMathOperator{\edim}{edim}
\DeclareMathOperator{\depth}{depth}
\DeclareMathOperator{\rank}{rank}
\newcommand{\m}{\mathfrak m}
\newcommand{\Dbfg}{D^b_{fg}}
\newcommand{\Dpfg}{D^+_{fg}}
\DeclareMathOperator{\soc}{soc}
\newcommand{\lt}{\otimes_R^{\mathbf L}}
\newcommand{\RHom}{\mathbf R\!\Hom_R}
\newcommand{\EE}{\mathbb E}
\newcommand{\Z}{\mathbb Z}
\DeclareMathOperator{\Cone}{Cone}
\newcommand{\norm}[1]{\lVert#1\rVert}

\allowdisplaybreaks[1]
\title[Exponential growth of Bass numbers]{Exponential growth of Bass numbers over local rings}
\author[Lyle]{Justin Lyle}
\email[Justin Lyle]{jll0107@auburn.edu}
\urladdr{https://jlyle42.github.io/justinlyle/}
\address{Department of Mathematics and Statistics \\ 305 W Samford Avenue \\
Auburn University, AL 36849}
\date{}
\subjclass[2020]{Primary 13D02, 13D07, 13H10}
\keywords{Bass numbers, canonical modules, Betti numbers, semidualizing complexes, curvature}
\begin{document}
\begin{abstract}
We prove that the Bass numbers of every non-Gorenstein local ring
grow exponentially, thereby answering a question of Jorgensen and
Leuschke on the growth of the Betti numbers of the canonical module.
In the Cohen--Macaulay case, we give an explicit exponential lower
bound in terms of the multiplicity and type of the ring. More generally,
we show that the Betti numbers of every semidualizing complex over
a local ring $R$ which is not isomorphic to a shift of $R$ grow
exponentially. Finally, for every finitely generated module $M$ of
infinite projective dimension over a local ring $R$, we prove that
the $n$th roots of its Betti numbers converge to its curvature
$\lambda$ and that there exists a constant $a>0$ depending on $R$
and $M$ such that
$\beta_n^R(M)\ge a\lambda^n$ \mbox{for all $n\ge0$}.
\end{abstract}
\maketitle

\section{Introduction}

Let $(R,\m,k)$ be a commutative Noetherian local ring. If $R$ is
Cohen--Macaulay and admits a canonical module $\omega_R$, then
$\omega_R$ serves as a test module for the Gorenstein condition in
several senses. For instance, $R$ is Gorenstein if and only if
$\omega_R$ has finite Gorenstein dimension (see, e.g.,
\cite[Corollary~5.1]{ATY}). In a similar vein, Jorgensen and
Leuschke \cite[p.~647]{JL}
asked whether the Betti numbers of $\omega_R$ must grow exponentially
whenever $R$ is not Gorenstein.

Jorgensen and Leuschke themselves \cite[Proposition~1.1]{JL} proved exponential
growth in several cases, including Cohen--Macaulay rings of
codimension at most three. Since the $n$th Betti number of $\omega_R$
is the $(\dim(R)+n)$th Bass number of $R$, one may dispense with the Cohen--Macaulay assumption and ask more generally
whether the Bass numbers of every non-Gorenstein local ring grow
exponentially. Christensen, Striuli and Veliche
\cite[Theorem~1.2]{CSV} established growth results for several
families, including certain Golod rings and fiber products, Artinian rings
whose socle is not contained in $\m^2$, rings with $\m^3=0$ and
Teter rings, while Avramov \cite[Theorem~4.1]{AC} treated rings of
embedding codepth at most three. More recently, Kimura
\cite[Corollaries~6.5 and~6.10]{Ki} proved exponential growth for
non-Gorenstein Cohen--Macaulay rings that are positively graded
domains over a field or quotients of Gorenstein local rings by
monomial ideals in a regular sequence.

We give an affirmative answer to the question of Jorgensen and
Leuschke in full generality, obtaining a lower bound which holds at every step of the
resolution. In fact, we establish exponential growth of the Bass
numbers of an arbitrary non-Gorenstein local ring.

Throughout, we let $d:=\depth(R)$. Since the Bass numbers of $R$
vanish in degrees less than $d$, and as we are motivated by Betti numbers of the canonical module, it will be convenient to set $b_n:=\dim_k\Ext_R^{d+n}(k,R)$ for each $n \ge 0$.
Thus $b_n$ is the $d+n$th Bass number of $R$, and if $R$ is
Cohen--Macaulay with canonical module $\omega_R$, then
$b_n=\beta_n^R(\omega_R)$.

\pagebreak[4]
\enlargethispage{.9\baselineskip}
\begin{mainthm}\label{A}
Suppose $R$ is not Gorenstein. Then the limit
\[
     \lambda:=\lim_{n\to\infty}b_n^{1/n}
\]
exists and satisfies $1<\lambda<\infty$. Moreover, there exist
constants $a,\delta_R>0$ depending only on $R$ such that for all
$n\ge0$ we have
\[
     b_n\ge a\lambda^n\qquad\text{and}\qquad
     \frac{b_n}{b_0+\cdots+b_n}>\delta_R.
\]
If $R$ is Cohen--Macaulay of multiplicity $e$ and type $t$, then for all $n\ge0$ we have
\begin{equation}\label{explicit}
                 \frac{b_n}{b_0+\cdots+b_n}>2^{\,4-5e/t}.
\end{equation}
\end{mainthm}

For any $1<\alpha<\lambda<\gamma$ we have $\alpha^n<b_n<\gamma^n$
for all large $n$, so that the Bass numbers of $R$ grow exponentially
in the sense of \cite{JL}.
We note also that there is an integer $q\ge1$ such that
$b_{i+q}>2b_i$ for every $i\ge0$. Indeed, if $\delta>0$ is such that
$b_n>\delta(b_0+\cdots+b_n)$ for all $n\ge0$, then
$b_0+\cdots+b_{n-1}<(1-\delta)(b_0+\cdots+b_n)$ for all $n\ge1$.
Iterating this inequality, we see that for all $i\ge0$ and $q\ge1$
\begin{equation}\label{intervalbass}
             b_{i+q}>\delta(1-\delta)^{-q}b_i.
\end{equation}
Thus it suffices to choose $q$ so that $\delta(1-\delta)^{-q}\ge2$,
and if $R$ is Cohen--Macaulay, it follows from \eqref{explicit}
that we may choose $q$ in terms of $e/t$ alone.

Theorem~\ref{A} also answers the questions of Huneke recorded in
\cite[Question~A]{SW}, the growth part of \cite[Question~1.3]{CSV}
and the question on strongly exponential growth in
\cite[Question~4.2(4)]{AC}.

Theorem~\ref{A} is a consequence of a more general theorem we prove about semidualizing complexes. In particular, we obtain Theorem~\ref{A} by applying Theorem~\ref{semigrowth} to a
normalized dualizing complex over $\widehat R$. This more general
result on the Betti numbers of semidualizing complexes answers
parts (c), (d) and (e) of Sather-Wagstaff's Question~4.5 in \cite{SW}.

\subsection*{The exponential rate}
It is natural to ask to what extent Theorem~\ref{A} holds for the
Betti numbers of an arbitrary finitely generated $R$-module $M$
of infinite projective dimension. Recall that the $n$th Betti
number and the curvature of $M$ are given by
\[
 \beta_n^R(M):=\dim_k\Tor_n^R(k,M)\qquad\text{and}\qquad
 \curv_R(M):=\limsup_{n\to\infty}\beta_n^R(M)^{1/n}.
\]
Note that by \cite[Remark~4.2.3(2) and~(5)]{Av} we have
$1\le\curv_R(M)<\infty$ whenever $M$ has infinite projective dimension.
\par\nopagebreak[4]
\begin{mainthm}\label{B}
Let $M$ be a finitely generated $R$-module of infinite projective
dimension and set $\lambda:=\curv_R(M)$. Then
\[
     \lim_{n\to\infty}\beta_n^R(M)^{1/n}=\lambda.
\]
In fact, there exists a constant $a>0$ depending on $R$ and $M$
such that for all $n\ge0$ we have
\[
     \beta_n^R(M)\ge a\lambda^n.
\]
\end{mainthm}

In particular, the Poincar\'e series $P_M^R(z):=\sum_{n\ge0}\beta_n^R(M)z^n$
diverges at every point on its circle of convergence, since
$|\beta_n^R(M)z^n|\ge a$ for all $n\ge0$ whenever $|z|=1/\lambda$.

Avramov defined curvature as above using a limsup \cite[p.~320]{extremal}, but Theorem~\ref{B} shows it can be taken as a limit. It remains an open question of
Avramov \cite[Problem~4.3.6]{Av} whether the consecutive ratios
$\beta_{n+1}^R(M)/\beta_n^R(M)$ always converge to $\lambda$.

For $\lambda>1$, Avramov \cite[Problem~4.3.9]{Av} asks whether
$\beta_n^R(M)\sim\alpha\lambda^n$ for some $\alpha>0$. For the graded
formulation see Peeva and Stillman \cite[Problem~11.11]{PS},
where we interpret curvature as defined above. We note that the
expression given for curvature in \cite[p.~177]{PS} is the
refinement of complexity suggested by Avramov in \cite[p.~41]{Av}.

While Theorem~\ref{B} shows that $\beta_n^R(M)/\lambda^n$ is bounded
away from zero, we provide Example~\ref{ex:tensor} to show that this quotient can tend to infinity
even when the consecutive ratios converge to $\lambda$. Indeed, for
each $w\ge2$ we give a standard graded Artinian algebra over which
the quotient grows like a positive constant times $n^{w-1}$ for
both the residue field and the canonical module.

In forthcoming work, we use methods similar to those in the proof of
Theorem~\ref{B} to resolve three questions of Avramov on complexity and
curvature
\cite[Problems~4.3.4, 4.3.7 and~4.3.8]{Av}.

\enlargethispage{0.6\baselineskip}
\subsection*{Outline of the proofs}
\looseness=-1 We first prove Theorem~\ref{B}, which we apply to a sufficiently
high syzygy of a dualizing complex to obtain the limit in
Theorem~\ref{A}. Indeed, suppose $R$ is not Gorenstein and let $D$
be a dualizing complex for $\widehat R$ shifted so that $H_0(D)$ is
its lowest nonzero homology module. As we recall in Section~\ref{semi},
$\beta_n^{\widehat R}(D)=b_n>0$ for all $n\ge0$, so for
$j\ge\sup H(D)$ the $j$th syzygy $\Omega_{\widehat R}^j(D)$ of $D$
has Betti numbers $b_j,b_{j+1},\ldots$. Applying Theorem~\ref{B}
over $\widehat R$ also gives $b_n\ge a'\lambda^{n-j}$ for all $n\ge j$ and some
$a'>0$, whence $b_n\ge a\lambda^n$ for some $a>0$ and all $n\ge0$.
It remains to bound $b_n/(b_0+\cdots+b_n)$ from below, as a
positive lower bound independent of $n$ also gives $\lambda>1$
by \eqref{intervalbass}.

To obtain both the lower bound at the curvature in Theorem~\ref{B}
and the partial-sum bound in Theorem~\ref{A}, we compare the Betti
numbers of a complex with the lengths of its homology modules.
We use the notation for complexes fixed at the end of this section.

To illustrate the argument, let $p\ge0$ and let $N\in\Dbfg(R)$
with $\ell_R(H(N))<\infty$,
$H_0(N)\ne0$ and $H_i(N)=0$ for $i\notin[0,p]$. Computing $k\lt N$
using a minimal free resolution of $k$, we see that
\begin{equation*}\tag{$\ast$}
 \beta_{p+1}^R(N)\le
 \sum_{i=0}^p\beta_{p+1-i}^R(k)\ell_R(H_i(N)).
\end{equation*}
Suppose we could repeatedly replace $N$ by a complex $N'$ satisfying
the same hypotheses as $N$ and such that
\[
 \begin{aligned}
 \ell_R(H_i(N'))&\le\sum_{j=0}^i\ell_R(H_j(N))
      &&\text{for }0\le i\le p\quad\text{and}\\
 \beta_i^R(N')&\ge\sum_{j=0}^i\beta_j^R(N)
      &&\text{for }0\le i\le p+1.
 \end{aligned}
\]
When $p=0$, we may identify $N$ with $H_0(N)$, in which case
$(\ast)$ reads $\beta_1^R(N)\le\beta_1^R(k)\ell_R(N)$. At each step
the first Betti number increases by at least one, while the length
cannot increase. More generally, after $s$ steps the right hand side
of $(\ast)$ is bounded above by a polynomial in $s$ of degree at most
$p$, whereas the initial value of $\beta_0^R(N)$ alone contributes at
least $\binom{s+p}{p+1}\beta_0^R(N)$ to the left hand side. Thus
we cannot continue indefinitely.

\looseness=-1 To see how the partial sums arise, let $F$ be a minimal complex of
free $R$-modules with $F_i=R$ for $0\le i\le p+1$ and $F_i=0$
otherwise, and set $N':=F\otimes_R N$. Since the filtration of $N'$
by the subcomplexes $F_{\le j}\otimes_R N$ has successive quotients
$\Sigma^j N$ for $0\le j\le p+1$, the first inequality follows from
the long exact sequences in homology, while the second is an equality
since $k\otimes_R F$ has zero differential. The difficulty is that $N'$
may have nonzero homology in degrees greater than $p$.

To address this difficulty in the proof of Theorem~\ref{B}, we
reformulate the above argument in terms of length functions in
Section~\ref{rate}. For instance, if $f_i(Z):=\ell_R(H_i(N\lt Z))$,
then $f_i(R)=\ell_R(H_i(N))$ and $f_i(k)=\beta_i^R(N)$.
We take $p:=\dim(R)$ and begin with $N$ the Koszul complex on a
system of parameters of $R$. At each step we
replace $f_i(Z)$ by an average of $f_i(\Omega_R^n(M)\lt Z)$ over $n$.
The averaging functional of Lemma~\ref{station} sends the sequence
$(\beta_{n+j}^R(M))_{n\ge0}$ to $\lambda^j$, so dividing the values
in degree $i$ by $\lambda^i$ gives the partial sums above. We show that if
$\inf_{n\ge0}(\beta_n^R(M)/\lambda^n)=0$, the resulting functions
vanish on $R$ in degrees greater than $p$ at every step, which
would allow us to iterate indefinitely, a contradiction.

\begin{samepage}
To address the same difficulty in the proof of Theorem~\ref{A},
we take a different approach. Set $p:=\dim(R)-\depth(R)$ and suppose that
for some $n>p$ the sum $b_{n-p}+\cdots+b_n$ is small compared to
$b_0+\cdots+b_n$. Let $P$ be a minimal free resolution of $D$ over
$\widehat R$. In Section~\ref{finite} we use a truncation
$P_{\le m}$ with $p<m\le n$ and its dual to construct a complex whose ranks in
degrees $0$ through $p+1$ are nearly equal. After tensoring with
this complex we truncate to ensure the vanishing above degree $p$
and bound the resulting errors so that the comparison in
Lemma~\ref{obstruction} still yields a contradiction after finitely
many steps. In Section~\ref{semi} we use the fact that $D$ is
semidualizing to choose the initial complex and apply
Lemma~\ref{neighbors} to bound $b_{n-p}+\cdots+b_n$ above by a
constant multiple of $b_n$. When $R$ is Cohen--Macaulay, we obtain the
sharper bound by a separate argument with finite-length modules.
\par\end{samepage}

\enlargethispage{0.9\baselineskip}
\subsection*{Notation and conventions}
Throughout, we let $(R,\m,k)$ be a commutative Noetherian local ring
and set $d:=\depth(R)$. For each $n\ge0$ we let
$b_n:=\dim_k\Ext_R^{d+n}(k,R)$ denote the $(d+n)$th Bass number of $R$.
Unless otherwise stated, all modules are assumed to be finitely generated.
For an $R$-module $M$ we let $\ell_R(M)$ denote its length,
$\mu_R(M):=\dim_k(M/\m M)$ its minimal number of generators, and
$\Omega_R^i(M)$ its $i$th syzygy in a minimal free resolution over $R$,
where $\Omega_R^0(M):=M$. We view $M$ as a complex concentrated
in degree zero.

We index complexes homologically, and we let $D(R)$ denote the derived category of $R$-modules. For
an $R$-complex $X$ we set $H(X):=\bigoplus_{i\in\Z}H_i(X)$, we let
$\Dbfg(R)$ denote the full subcategory of $D(R)$ consisting of those
$R$-complexes $X$ for which $H(X)$ is finitely generated over $R$,
and we let $\Dpfg(R)$ be the full subcategory consisting of those $X$ for which
each $H_i(X)$ is finitely generated over $R$ and $H_i(X)=0$ for
$i\ll0$. We extend the definitions of Betti numbers and curvature to
$X\in\Dpfg(R)$ by setting
\[
 \beta_n^R(X):=\dim_k H_n(k\lt X)\qquad\text{and}\qquad
 \curv_R(X):=\limsup_{n\to\infty}\beta_n^R(X)^{1/n}.
\]

For an $R$-complex $X$ with
differential $\partial_i^X\colon X_i\to X_{i-1}$ and $j\in\Z$,
we let $\Sigma^j X$ denote the complex with
\[
 (\Sigma^j X)_i:=X_{i-j}
 \quad\text{and}\quad
 \partial_i^{\Sigma^j X}:=(-1)^j\partial_{i-j}^X .
\]
We set
\[
 \inf H(X):=\inf\{i\in\Z\mid H_i(X)\ne0\}\quad\text{and}\quad
 \sup H(X):=\sup\{i\in\Z\mid H_i(X)\ne0\},
\]
where $\inf\varnothing=+\infty$ and $\sup\varnothing=-\infty$.

For $X,Y\in D(R)$ we set
\[
 \Ext_R^i(X,Y):=H_{-i}(\RHom(X,Y))
 \quad\text{and}\quad
 \Tor_i^R(X,Y):=H_i(X\lt Y).
\]
For a chain map $f\colon X\to Y$, we use the convention
$\Cone(f)_i=Y_i\oplus X_{i-1}$ with differential
$(y,x)\mapsto(\partial_i^Y(y)+f_{i-1}(x),-\partial_{i-1}^X(x))$.

We write $X_{\le j}$ and $X_{\ge j}$ for the brutal truncations of
$X$ obtained by setting $X_i=0$ for $i>j$ and $i<j$, respectively.
For a complex $F$ of finitely generated free $R$-modules and an
$R$-complex $X$, by filtering $F\otimes_R X$ by the terms of $F$
we mean taking the filtration by the subcomplexes $F_{\le j}\otimes_R X$,
whose successive quotients are isomorphic to $(\Sigma^j X)^{\oplus\rank_R(F_j)}$.

We let $\tau_{\le j}(X)$ and $\tau_{\ge j}(X)$ denote the corresponding soft
truncations, so that
\[
 \begin{aligned}
 \tau_{\le j}(X)&=\big(\cdots\to 0\to\coker(\partial^X_{j+1})
                   \to X_{j-1}\to\cdots\big)\quad\text{and}\\
 \tau_{\ge j}(X)&=\big(\cdots\to X_{j+1}\to\ker(\partial^X_j)
                   \to 0\to\cdots\big),
 \end{aligned}
\]
where the cokernel and kernel occur in degree $j$.
In particular, we have a natural triangle
$\tau_{\ge j+1}(X)\to X\to\tau_{\le j}(X)\to\Sigma\tau_{\ge j+1}(X)$
in $D(R)$.

Let $X\in\Dbfg(R)$ and let $P$ be a minimal free resolution of $X$
over $R$. For $j\in\Z$, we set
\[
 \Omega_R^j(X):=\coker(\partial_{j+1}^P)
\]
and refer to this module as the $j$th syzygy of $X$. Note that if
$j\ge\sup H(X)$, then $\Sigma^{-j}P_{\ge j}$ is a minimal free
resolution of $\Omega_R^j(X)$, so that for all $i\ge0$ we have
\[
 \beta_i^R(\Omega_R^j(X))=\beta_{i+j}^R(X).
\]

\section{Neighboring Betti numbers}\label{neighbors-section}

For modules of infinite projective dimension, Kimura
\cite[Theorem~2.2]{Ki} gives a uniform lower bound on
$\beta_{i+1}^R(M)/\beta_i^R(M)$ for $i>\depth(R)$ and a uniform upper
bound for $i>\depth(R)+\edim(R)$. We extend these bounds to complexes
and refine the starting indices. Our proof of the lower bound is an
adaptation of Kimura's argument in the depth zero case to the highest
nonzero Koszul homology of a system of parameters. As in the proof
of \cite[Theorem~2.2]{Ki}, we use the lower bound to obtain the upper
bound, though our argument proceeds by estimating the lengths of the
Koszul homology modules of syzygies and appealing to the nonnegativity
of the Euler characteristic.

Fix a system of parameters $\boldsymbol{x}$ for $R$ and set
$K:=K(\boldsymbol{x},R)$. Note that
$\sup H(K)=\dim(R)-d$.

\begin{lemma}\label{neighbors}
There is a constant $\rho\ge1$, depending only on $R$, such that
for any $0\not\simeq Z\in\Dbfg(R)$ we have
\[
\begin{aligned}
 \rho^{-1}\beta_i^R(Z)&\le\beta_{i+1}^R(Z)
        &&\text{if } i>\sup H(Z)+\depth(R)\quad\text{and}\\
 \beta_{i+1}^R(Z)&\le\rho\,\beta_i^R(Z)
        &&\text{if } i\ge\sup H(Z)+\max\{0,\dim(R)-1\}.
\end{aligned}
\]
More precisely, set $a:=\sup H(Z)$, $b:=\sup H(K\otimes_R Z)$ and $c:=\sup H(K)$.
The first inequality holds for $i>b-c$ and the second for
$i\ge\max\{a,b-1\}$.

In particular, for a nonzero $R$-module $M$ the two ranges are
\[
 i>\depth(R)-\depth_R(M)\quad\text{and}\quad
 i\ge\max\{0,\dim(R)-\depth_R(M)-1\},
\]
respectively.
\end{lemma}
\begin{proof}
It suffices to establish the first inequality for $i>b-c$ and the
second for $i\ge\max\{a,b-1\}$. Indeed, since $b\le a+\dim(R)$ and
$c=\dim(R)-d$, we have
\[
 b-c\le a+d\qquad\text{and}\qquad
 \max\{a,b-1\}\le a+\max\{0,\dim(R)-1\}.
\]
Moreover, when $Z=M$ is a nonzero $R$-module, we have $a=0$ and
$b=\dim(R)-\depth_R(M)$.

Let $F$ be a minimal free resolution of $Z$, so that
$\rank_R(F_j)=\beta_j^R(Z)$, and for each $j\in\Z$ set
$Y_j:=\Sigma^{-j}F_{\ge j}$.
For $X\in\Dpfg(R)$ we write $\mathcal H_q(X):=H_q(K\otimes_R X)$
and $\ell_q(X):=\ell_R(\mathcal H_q(X))$, where the latter is finite
since $(\boldsymbol{x})$ annihilates $\mathcal H_q(X)$.

For each $r\in\Z$ consider the triangle
\begin{equation}\label{syzygy-triangle}
 Y_{r+1}\xrightarrow{\alpha_r} F_r\longrightarrow Y_r
                       \longrightarrow\Sigma Y_{r+1},
\end{equation}
where $F_r$ is concentrated in degree zero and
$(\alpha_r)_0=(-1)^r\partial^F_{r+1}$. Indeed, the mapping cone of
$\alpha_r$ has differential $(-1)^r\partial^F_{i+r}$ in each
degree $i\ge1$ and hence identifies with $Y_r$. For $q>c$,
\eqref{syzygy-triangle} with $r=j-1$ gives that
$\mathcal H_q(Y_j)\cong\mathcal H_{q+1}(Y_{j-1})$. Iterating to
an index $l<\min\{j,\inf H(Z)\}$, where $Y_l=\Sigma^{-l}F$, gives
$\mathcal H_q(Y_j)\cong \mathcal H_{q+j}(Z)$ for $q>c$.
Thus for $j>b-c$ the map $\mathcal H_c(Y_j)\to \mathcal H_c(F_{j-1})$ is injective,
since the preceding term is $\mathcal H_{c+1}(Y_{j-1})\cong \mathcal H_{c+j}(Z)=0$.

Set $L:=\coker(\partial^K_{c+1})$. The submodules $\mathcal H_c(R)\cap\m^sL$
of $L$ stabilize since $\mathcal H_c(R)$ has finite length, and their
intersection is zero by the Krull intersection theorem. Thus for
some $s$ we have an embedding of $\mathcal H_c(R)$ into
$W:=L/\m^sL$, which we will use again in Section~\ref{semi}.
The projection $K\to\Sigma^c W$ induces
a natural map
$\mathcal H_c(X)\to H_0(W\otimes_R X)$ on complexes of free modules. This map
is injective for $X=F_{j-1}$, hence also for $X=Y_j$ when $j>b-c$,
by naturality along $Y_j\to F_{j-1}$. As $(Y_j)_0=F_j$ and
$\mathcal H_c(R)$ embeds in $W$, it follows that for all $j>b-c$ we have
\[
 \ell_c(Y_j)\le\ell_R(W)\min\{\beta_{j-1}^R(Z),\beta_j^R(Z)\}.
\]
Moreover, $\mathcal H_c(F_j)\to \mathcal H_c(Y_j)$ kills the socle of its source for
$j>b-c$. Indeed, its composite with the injection into $\mathcal H_c(F_{j-1})$
is induced by $(-1)^{j-1}\partial^F_j$, whose entries are in $\m$. Since $\mathcal H_c(R)$ has nonzero
socle, the kernel has length at least $\beta_j^R(Z)$.
For all $j>b-c$, exactness gives that
\[
             \beta_j^R(Z)\le \ell_c(Y_{j+1})\le\ell_R(W)\beta_{j+1}^R(Z),
\]
which gives the lower estimate with constant $\ell_R(W)$.

For each $1\le q\le c$, we claim that there is a constant $C_q$
depending only on $R$ such that for all $j>b-q$ we have
\[
 \ell_q(Y_j)\le C_q\min\{\beta_{j-1}^R(Z),\beta_j^R(Z)\}.
\]
We have proved this for $q=c$ if $c>0$. For $q<c$, it follows from
\eqref{syzygy-triangle} with $r=j-1$ that
\[
 \ell_q(Y_j)\le \ell_q(R)\beta_{j-1}^R(Z)+\ell_{q+1}(Y_{j-1}).
\]
Since $j-1>b-(q+1)\ge b-c$, descending induction bounds the right side
by a constant times $\beta_{j-1}^R(Z)$, and the lower estimate bounds
$\beta_{j-1}^R(Z)$ by $\ell_R(W)\beta_j^R(Z)$.

For an $R$-module $N$, set $\chi(N):=\sum_q(-1)^q\ell_q(N)$.
The long exact sequence in Koszul homology gives that $\chi$ is
additive on short exact sequences, and by
\cite[Chapter~IV, $\mathsection$A.3, Theorem~1 and its Corollary]{Se}
we have $\chi(N)\ge0$.

For $j\ge\max\{a+1,b\}$, both $Y_j$ and $Y_{j-1}$ represent modules
in degree zero, so that by \eqref{syzygy-triangle} with $r=j-1$
and additivity we have
$\chi(Y_j)=\chi(R)\beta_{j-1}^R(Z)-\chi(Y_{j-1})\le\chi(R)\beta_{j-1}^R(Z)$.

Since $\mathcal H_q(Y_j)\cong\mathcal H_{q+j}(Z)=0$ for $q>c$ and
$j>b-q$ for $1\le q\le c$, it follows that
\[
 \beta_j^R(Z)\le \ell_0(Y_j)\le\chi(Y_j)+\sum_{q=1}^c \ell_q(Y_j)
 \le\left(\chi(R)+\sum_{q=1}^c C_q\right)\beta_{j-1}^R(Z),
\]
where the first inequality follows from minimality and the choice of
parameters in $\m$, and both sums are empty when $c=0$.
Taking $i=j-1$ now gives the upper estimate.
\end{proof}

\subsection*{Sharpness of the uniform bounds}
For each dimension $h$ both uniform starting indices in
Lemma~\ref{neighbors} are sharp, even for modules of infinite projective
dimension over a fixed non-Gorenstein Cohen--Macaulay ring. Let $A=k[x_1,\ldots,x_h]_{(x_1,\ldots,x_h)}$
and $R=A[y_1,y_2]/(y_1,y_2)^2$. This finite free local extension preserves
minimal resolutions under base change. The $x_i$ form a regular sequence
on $R$, and $B=R/(x_1,\ldots,x_h)$ has socle dimension two.

To ensure that the modules in both families of examples have
infinite projective dimension over $R$, we take the residue field
$k$ as a direct summand in each case.
For $U_N=B^{\oplus N}\oplus k$, the Koszul resolution of $B$ gives that
\[
       \frac{\beta_{h+1}^R(U_N)}{\beta_h^R(U_N)}
       =\frac{\beta_{h+1}^R(k)}{N+\beta_h^R(k)}\longrightarrow0,
\]
which shows that the lower estimate cannot begin at $i=\depth(R)$.

For $h\ge2$ and $n\ge1$, take a finite-length graded module over
$k[x_1,\ldots,x_h]$ with a pure resolution of degrees
\[
         d_j=jn\quad\text{for }0\le j<h\qquad\text{and}\qquad d_h=(h-1)n+1.
\]
Such modules exist by Eisenbud--Schreyer \cite[Theorem~0.1]{ES},
and by localizing at the homogeneous maximal ideal we obtain an
$A$-module $M_n$ with the same Betti numbers. It follows from the Herzog--K\"uhl formula
\cite[p.~860]{ES} that
\[
 \frac{\beta_{h-1}^A(M_n)}{\beta_{h-2}^A(M_n)}
 =\frac{\prod_{j\ne h-2}|d_j-d_{h-2}|}
        {\prod_{j\ne h-1}|d_j-d_{h-1}|}
 =\frac{n+1}{h-1}.
\]
For $X_n=(R\otimes_A M_n)\oplus k$, the inequality
$\beta_{h-2}^A(M_n)\ge1$ gives that
\[
 \frac{\beta_{h-1}^R(X_n)}{\beta_{h-2}^R(X_n)}
 \ge \frac{n+1}{(h-1)(1+\beta_{h-2}^R(k))}\longrightarrow\infty,
\]
so that no uniform upper bound holds at $i=h-2$. For $h=0,1$ the upper
estimate starts at $i=0$ and fails at $i=-1$ for every nonzero module.

The modules in both families have depth zero, but by adjoining
$r$ indeterminates to $R$ and localizing at the maximal ideal
generated by $\m$ and the new indeterminates, we increase the
dimension and depth of the ring and the depth of each module by $r$
while preserving the Betti numbers. Thus the same examples give
sharpness for any prescribed module depth.

\section{Homology lengths and the exponential rate}\label{rate}

In this section we prove Theorem~\ref{B} by comparing the values
of certain length functions on $R$ and $k$. We will use the same
comparison later in the proof of Theorem~\ref{main}(2).

Throughout this section and Section~\ref{finite} we let $p\ge0$
be an integer, taking $p=\dim(R)$ in the proof of Theorem~\ref{B}
and $p=\dim(R)-\depth(R)$ in Section~\ref{semi}.

\subsection*{Length functions}
Since $X\lt Y$ need not belong to $\Dbfg(R)$ even when
$X,Y\in\Dbfg(R)$, we work in $\Dpfg(R)$, which is closed
under $-\lt -$. By a \emph{family of length functions} we mean a family
of functions $f_i$, $i\in\Z$, from the isomorphism classes in
$\Dpfg(R)$ to $\mathbb R_{\ge0}$, additive on finite direct sums,
and satisfying the following conditions:
\begin{enumerate}
\item[\rm (i)] $f_i(Z)=0$ for $i<\inf H(Z)$, and
$f_i(\Sigma Z)=f_{i-1}(Z)$.
\item[\rm (ii)] For each triangle $X\to Y\to Z\to\Sigma X$ one has
$f_i(Y)\le f_i(X)+f_i(Z)$.
\end{enumerate}

A key example is to take $f_i(Z):=\ell_R(H_i(K\otimes_R Z))$.
More generally, if $N\in\Dbfg(R)$ with $\ell_R(H(N))<\infty$ and
$H_i(N)=0$ for $i\notin[0,p]$, then the functions
$f_i(Z):=\ell_R(H_i(N\lt Z))$ form such a family, where finiteness
of the lengths follows by filtering a free resolution of $Z$ by its terms.

Rotating the triangle in (ii), we see that
\begin{equation}\label{rotate}
       -f_{i+1}(Z)\le f_i(Y)-f_i(X)\le f_i(Z).
\end{equation}
In particular, if $\inf H(Z)\ge m+1$, then $f_i(X)=f_i(Y)$ for $i<m$. Another rotation gives the dimension
shift $f_i(X)=f_{i+1}(Z)$ whenever $f_i(Y)=f_{i+1}(Y)=0$.

Let $V$ be a bounded below complex of finitely generated free
$R$-modules and $Z\in\Dpfg(R)$. Filtering $V$ by its brutal
truncations, we see that
\begin{equation}\label{filterf}
        f_i(V\otimes_R Z)\le \sum_j\rank_R(V_j)f_{i-j}(Z).
\end{equation}
Indeed, the cone of $V_{\le q}\otimes_R Z\to V\otimes_R Z$ is
isomorphic in $D(R)$ to $V_{\ge q+1}\otimes_R Z$, and
$\inf H(V_{\ge q+1}\otimes_R Z)\ge q+1+\inf H(Z)$.
Thus for $q>i-\inf H(Z)$ it suffices to apply (ii) successively
to the triangles induced for $j\le q$ by the inclusions
\[
 V_{\le j-1}\otimes_R Z\longrightarrow V_{\le j}\otimes_R Z.
\]
If $V$ is minimal and $Z=k$, equality holds since
the differential on $V\otimes_R k$ is zero.

The following lemma makes precise the comparison of partial sums
outlined in the introduction. For each integer $p\ge0$ we set
$\nu_p:=\max_{1\le j\le p+1}\beta_j^R(k)$.

\begin{lemma}\label{obstruction}
Let $p\ge0$ and $s\ge1$ be integers and let $\lambda\ge1$ be a real number.
Suppose $f^0,\ldots,f^s$
are families of length functions with $f_i^r(R)=0$ for $i>p$.
For each $0\le r<s$, let $0\le\theta_r\le1$ and $z_r\ge0$ and assume that
\begin{equation}\label{convolve}
\begin{aligned}
 f_i^{r+1}(R)&\le\sum_{j=0}^i\lambda^j f_{i-j}^r(R)
                                      &&\text{for }0\le i\le p\quad\text{and}\\
 f_i^{r+1}(k)&\ge(1-\theta_r)\sum_{j=0}^i\lambda^j f_{i-j}^r(k)
         -\mathbf 1_{\{i=p+1\}}z_r &&\text{for }0\le i\le p+1.
\end{aligned}
\end{equation}
Then
\begin{equation}\label{compare}
 f_0^0(k)\binom{s+p}{p+1}\prod_{r<s}(1-\theta_r)
 \le \nu_p\binom{s+p}{p}\sum_{i=0}^p f_i^0(R)+\sum_{r<s}z_r .
\end{equation}
\end{lemma}
\begin{proof}
Dividing the inequalities in \eqref{convolve} by $\lambda^i$ gives
ordinary partial sums of the terms $\lambda^{-j}f_j^r(R)$ and
$\lambda^{-j}f_j^r(k)$, respectively, with $z_r/\lambda^{p+1}\le z_r$.
If we take $s$ successive partial sums of a sequence $(a_j)_{j\ge0}$,
then for $0\le j\le i$ the coefficient of $a_j$ in the $i$th entry
of the resulting sequence is $\binom{s+i-j-1}{i-j}$. Summing over
$0\le i\le p$, we see that the coefficient of $a_0$ is
$\binom{s+p}{p}$, which also bounds the coefficient of each $a_j$
with $j>0$. Thus
\begin{equation}\label{sumbound}
 \sum_{i=0}^p\lambda^{-i} f_i^s(R)
       \le \binom{s+p}{p}\sum_{i=0}^p f_i^0(R).
\end{equation}
Over $k$, the additive error $z_r$ occurs only in degree $p+1$.
Each subsequent partial sum counts it once, and the later factors
$1-\theta_j$ can only decrease its contribution. Keeping just the
initial term in degree zero gives that
\[
 \lambda^{-p-1} f_{p+1}^s(k)
 \ge f_0^0(k)\binom{s+p}{p+1}\prod_{r<s}(1-\theta_r)-\sum_{r<s}z_r .
\]
Applying \eqref{filterf} to a minimal free resolution of $k$ with $Z=R$, we obtain that
\[
 \lambda^{-p-1} f_{p+1}^s(k)
 \le \lambda^{-p-1}\sum_{i=0}^p\beta_{p+1-i}^R(k)f_i^s(R)
 \le \nu_p\sum_{i=0}^p\lambda^{-i} f_i^s(R),
\]
which, combined with the preceding two estimates, gives \eqref{compare}.
\end{proof}

In the proof of Theorem~\ref{B} we will have $\theta_r=z_r=0$
for all $r$. In this case, if $f_0^0(k)>0$, the inequalities in
\eqref{convolve} cannot hold for arbitrarily large $s$ with $p$ and
$f^0$ fixed, since the ratio of the two binomial coefficients in
\eqref{compare} is $s/(p+1)$. To apply Lemma~\ref{obstruction} in the
proof of Theorem~\ref{main}(2), we allow for a factor of $1-\theta_r$
in the inequality for $k$ and an additional error $z_r$ in degree $p+1$.

\subsection*{A stationary average}
In the proof of Theorem~\ref{B} we will apply \eqref{filterf} to a
minimal free resolution of $\Omega_R^n(M)$, in which case the
coefficient of $f_{i-j}(Z)$ is $\beta_{n+j}^R(M)$. To obtain
\eqref{convolve}, we therefore seek a positive linear functional
which sends the sequence $(\beta_{n+j}^R(M))_{n\ge0}$ to $\lambda^j$
for each $j\ge0$, where $\lambda=\curv_R(M)$.

\pagebreak[4]
\begin{lemma}\label{station}
Let $\beta=(\beta_n)_{n\ge0}$ be a positive sequence with
$\sup_n \beta_{n+1}/\beta_n<\infty$ and
$\lambda=\limsup_n \beta_n^{1/n}>0$. Let $X_\beta$ be the real vector
space of sequences $f=(f(n))_{n\ge0}$ with
$\|f\|_\beta:=\sup_n |f(n)|/\beta_n<\infty$ and let
$\sigma\colon X_\beta\to X_\beta$ be given by $(\sigma f)(n)=f(n+1)$.
Then there is a positive linear functional $\EE$ on $X_\beta$ such that
\[
 \EE\beta=1\qquad\text{and}\qquad
 \EE(\sigma f)=\lambda\EE f\quad\text{for all }f\in X_\beta.
\]
\end{lemma}
\begin{proof}
The bound on consecutive ratios makes $\sigma$ a bounded operator.
No $f\in X_\beta$ can satisfy $(\sigma-\lambda)f\ge \beta$. Otherwise, with
$x_n=f(n)/\lambda^n$ and $y_n=\beta_n/\lambda^n$, one has
\[
 x_{n+1}-x_n\ge y_n/\lambda\ge\delta|x_n|
\]
with $\delta=\min\{1/2,\,1/(\lambda\|f\|_\beta)\}$. If some $x_n$ is
nonnegative then the sequence $(x_n)$ becomes positive and grows
at least geometrically, as must $(y_n)$ since $|x_n|\le\|f\|_\beta y_n$. If all $x_n$ are negative, then
$|x_{n+1}|\le(1-\delta)|x_n|$ and $y_n\le\lambda|x_n|$, and both conclusions contradict that $\limsup_n y_n^{1/n}=1$.

The distance of $\beta$ to the range of $\sigma-\lambda$ is therefore
one. Indeed, if $\|\beta-(\sigma-\lambda)g\|_\beta=\eta<1$,
then $f=g/(1-\eta)$ satisfies $(\sigma-\lambda)f\ge\beta$.
It follows that the functional $(\sigma-\lambda)g+t\beta\mapsto t$
has norm one on the sum of this range and $\mathbb R\beta$, and hence
extends by Hahn--Banach to a norm-one functional $\EE$ on $X_\beta$.
If $0\le f\le\beta$, then $\|\beta-f\|_\beta\le1$, whence $\EE f\ge0$,
and rescaling gives the positivity of $\EE$.
\end{proof}

\subsection*{Iteration along syzygies}

We are now ready for the proof of Theorem~\ref{B}:
\begin{proof}[Proof of Theorem~\ref{B}]
Set $p:=\dim(R)$, $\beta:=(\beta_n^R(M))_{n\ge0}$, and
$Y_n:=\Omega_R^n(M)$ and assume $M$ has infinite projective dimension. By Lemma~\ref{neighbors} the ratios $\beta_{n+1}^R(M)/\beta_n^R(M)$
are bounded above for all large $n$, so by enlarging the bound to
account for the remaining terms we obtain
$\beta_{n+1}^R(M)\le\rho_M\beta_n^R(M)$ for all $n\ge0$.

Let $\EE$ be as in Lemma~\ref{station} for the sequence $\beta$.
For $Z\in\Dpfg(R)$ and $i\in\Z$, we define $f_i^r(Z)$ inductively
on $r\ge0$ by setting
\[
 f_i^0(Z)=\ell_R(H_i(K\otimes_R Z))\qquad\text{and}\qquad
 f_i^{r+1}(Z)=\EE_n f_i^r(Y_n\lt Z),
\]
where the subscript on $\EE$ specifies the variable being averaged.
Suppose inductively that $f^r$ is a family of length functions, as
is the case for $r=0$. To see that $f_i^{r+1}(Z)$ is well defined,
we apply \eqref{filterf} to the minimal free resolution
$\Sigma^{-n}P_{\ge n}$ of $Y_n$, where $P$ is a minimal free
resolution of $M$. For nonzero $Z$ the bound
\begin{equation}\label{row}
 f_i^r(Y_n\lt Z)\le\sum_{j=0}^{i-\inf H(Z)}
                    \beta_{n+j}^R(M)f_{i-j}^r(Z)=O(\beta_n^R(M))
\end{equation}
follows as $\beta_{n+j}^R(M)\le\rho_M^j\beta_n^R(M)$ for fixed $i,r,Z$. Hence the average
exists at each step and gives a family of length functions by
positivity and linearity. Since $\EE_n \beta_{n+j}^R(M)=\lambda^j$, the
inequality for $Z=R$ and the equality for $Z=k$ in \eqref{row}
give \eqref{convolve} with $\theta_r=z_r=0$.

Suppose $\inf_n \beta_n^R(M)/\lambda^n=0$. We prove by induction on $r\ge0$ that for all $i>p$
\begin{equation}\label{vanish}
           f_i^r(R)=f_i^r(M)=0.
\end{equation}
The base case holds because $R$ and $M$
are modules and $K$ is zero in degrees above $p$.
Let $Z$ be an $R$-module. Rotating its syzygy triangle and using
the vanishing on $R$ at level $r$, we see for all $i>p$ that
\begin{equation}\label{shift}
             f_i^r(\Omega_R^1(Z))=f_{i+1}^r(Z).
\end{equation}
Indeed, in the triangle $\Omega_R^1(Z)\to F\to Z\to\Sigma\Omega_R^1(Z)$
the free term $F$ contributes zero in degrees $i$ and $i+1$.
Thus for $i>p$ we have $f_i^r(Y_n)=f_{i+n}^r(M)=0$, so that
averaging gives $f_i^{r+1}(R)=0$, and hence \eqref{shift} also holds
at level $r+1$.

Next apply $-\lt M$ to the triangle induced by the short exact
sequence $0\to Y_{n+1}\to R^{\oplus\beta_n^R(M)}\to Y_n\to0$.
For all $i>p$, the middle term contributes $\beta_n^R(M)f_j^r(M)=0$
in degrees $j=i,i+1$, so that the two rotated inequalities give that
\[
            f_{i+1}^r(Y_n\lt M)=f_i^r(Y_{n+1}\lt M).
\]
Averaging in $n$ gives $f_{i+1}^{r+1}(M)=\lambda f_i^{r+1}(M)$,
which together with \eqref{shift} and \eqref{row} at level $r+1$
gives that
\[
 \lambda^n f_{p+1}^{r+1}(M)
       =f_{p+1+n}^{r+1}(M)
       =f_{p+1}^{r+1}(Y_n)\le C_r \beta_n^R(M),
\]
where we may take $C_r=\sum_{j=0}^{p+1}\rho_M^j f_{p+1-j}^{r+1}(R)$,
independently of $n$. Our assumption then forces $f_{p+1}^{r+1}(M)=0$,
and the recurrence gives the remaining vanishings on $M$, completing
the induction.

Since $f_0^0(k)=1$, it follows from \eqref{vanish} and
Lemma~\ref{obstruction} with $\theta_r=z_r=0$ for all $r$ that
for every $s\ge1$ we have
\[
             \frac{s}{p+1}\le \nu_p\sum_{i=0}^p f_i^0(R),
\]
which is impossible since the right hand side is independent of $s$. Thus $\inf_{n\ge0}\beta_n^R(M)/\lambda^n>0$,
which gives the desired lower bound, while taking $n$th roots gives
the limit.
\end{proof}

\section{A finite criterion for partial sums}\label{finite}

As we saw in the introduction, to complete the proof of
Theorem~\ref{A} it suffices to show that the quotients
$b_n/(b_0+\cdots+b_n)$ are bounded away from zero. In this section
we give a criterion for bounding a partial sum of the Betti numbers
of a complex above by a constant multiple of the sum of its last
$p+1$ terms. In Section~\ref{semi} we will apply this criterion to
semidualizing complexes and use Lemma~\ref{neighbors} to obtain a
bound in terms of the last Betti number alone.

We let $E_R(k)$ denote the injective hull of $k$ over $R$ and set
\[
 (-)^*:=\Hom_R(-,R)\qquad\text{and}\qquad
 (-)^\vee:=\Hom_R(-,E_R(k)).
\]
For $Z\in D(R)$ such that
$\ell_R(H_i(Z))<\infty$ for all $i\in\Z$, we set
\[
 h_i(Z):=\ell_R(H_i(Z))\qquad\text{and}\qquad
 \norm{Z}:=\sum_{i\in\Z}h_i(Z),
\]
where we allow $\norm{Z}=\infty$.

Throughout this section, fix $C\in\Dbfg(R)$ with $\inf H(C)=0$
and an integer $p\ge0$. For $Z\in D(R)$ set
$Z^\dagger:=\Sigma^p\big((C\lt Z)^\vee\big)$, so that for all $i\in\Z$
we have $H_i(Z^\dagger)\cong H_{p-i}(C\lt Z)^\vee$. Thus even when
$Z\in\Dbfg(R)$, the complex $Z^\dagger$ may have nonzero homology
in arbitrarily low degrees. 

Set $c_i:=\beta_i^R(C)$ and
$B_n:=\sum_{i=0}^n c_i$, where $B_n=0$ for $n<0$. For $m\ge0$ let
\[
 w_m:=\frac{\sum_{j=\max\{0,m-p\}}^m c_j}{B_m}.
\]
Thus $w_m$ is the fraction of $B_m$ contributed by the last $p+1$
terms, so that in the case $p=0$ we in particular have $w_m=c_m/B_m$.

\pagebreak[4]
\begin{theorem}\label{main}
Fix $n\ge0$ with $c_i>0$ for $0\le i\le n$. Let $N_0\in\Dbfg(R)$
with $\norm{N_0}<\infty$, $\inf H(N_0)=0$, and $\sup H(N_0)\le p$.
Set $u=\beta_0^R(N_0)$, and suppose that
\begin{equation}\label{start}
 N_0\simeq\tau_{\ge0}(N_0^\dagger)\qquad\text{and}\qquad
 H_j(C\lt N_0)=0\quad\text{for all }p<j<n.
\end{equation}
Then the following hold:
\begin{enumerate}
\item If $p=0$, set $L_0=\norm{N_0}/(c_0u)$. Then $L_0\ge1$ and
\[
                     \frac{c_n}{B_n}\ge 2^{\,4-5L_0},
\]
with strict inequality if $L_0>1$.
\item For any $p\ge0$, set $\kappa=2p+4$ and recall that
$\nu_p=\max_{1\le j\le p+1}\beta_j^R(k)$.
For every integer $s>2(p+1)(\nu_p+1)\norm{N_0}/u$, we have
\[
                    w_n>\kappa^{\,1-2^s}.
\]
\end{enumerate}
\end{theorem}

When $C$ and $N_0$ are modules and $p=0$, condition \eqref{start}
reads
$N_0\cong(C\otimes_R N_0)^\vee$ and
$\Tor_j^R(C,N_0)=0$ for $1\le j<n$. For example, over an Artinian
ring we can take $C=E_R(k)$ and $N_0=R$, in which case
$N_0\simeq N_0^\dagger$ by Matlis duality and $L_0$ is the ratio
of the length of $R$ to its type. When $p>0$, part (2) will be combined with
Lemma~\ref{neighbors} to give a bound on $c_n/B_n$.

For $p=0$, one has $\nu_0=\edim(R)$, and part (2) reads
$c_n/B_n>4^{\,1-2^s}$ for $s>2(\edim(R)+1)\norm{N_0}/u$. This is
doubly exponential in $\norm{N_0}/u$, while the bound in part (1) is
singly exponential in $\norm{N_0}/(c_0u)$. In particular, the bound
in part (1), which gives the Cohen--Macaulay estimates in
Theorems~\ref{A} and~\ref{semigrowth}, does not follow from part (2).

\subsection*{Complementary truncations}\label{complementary}
In both parts of Theorem~\ref{main} we will replace $N$ by a
complex $N'$ obtained by tensoring $N$ with a bounded complex $T$
of finitely generated free $R$-modules and truncating in degree $p$.
We construct $T$ so that, when $w_m$ is small, the ranks of
$T_0,\ldots,T_{p+1}$ are nearly equal. We will then use
\eqref{cuts} to compare the duality maps for $N$ and $N'$.

Fix a minimal free resolution $P$ of $C$ and for $p<m\le n$, set
\[
 U=P_{\le m},\qquad Q=U\otimes_R U^*,\qquad
 a=B_m^2,\quad\text{and}\quad
 T=\bigoplus_{l=-m}^{m+1}\Sigma^{-l}Q_{\ge l}.
\]
We have $Q^*\cong Q$ by biduality and the symmetry isomorphism
which sends $x\otimes_R y$ to $(-1)^{ij}y\otimes_R x$ for $x\in U_i$
and $y\in(U^*)_j$.
Rotating the triangle associated to the inclusion
$Q_{\le l-1}\to Q$ and shifting by $1-l$ gives
\[
 \Sigma^{-l}Q_{\ge l}\longrightarrow
 \Sigma^{1-l}Q_{\le l-1}\longrightarrow
 \Sigma^{1-l}Q\longrightarrow \Sigma^{1-l}Q_{\ge l}.
\]
Since $Q^*\cong Q$, we have $(\Sigma^{-(1-l)}Q_{\ge1-l})^*
\cong\Sigma^{1-l}Q_{\le l-1}$. As $l\mapsto1-l$ permutes the
integers from $-m$ to $m+1$, taking the direct sum of these triangles
over $-m\le l\le m+1$ gives the triangle
\begin{equation}\label{cuts}
 T\longrightarrow T^*\longrightarrow
 \bigoplus_{l=-m}^{m+1}\Sigma^{1-l}Q\longrightarrow\Sigma T.
\end{equation}
Set $t_j:=\rank_R(T_j)$ and note that $t_0=a$, since each term of
$Q$ occurs exactly once in degree zero. As no term of $Q$ occurs more
than once in any fixed degree, we have $t_j\le a$ for all $j$, and
by construction $T_j=0$ for $j<0$.
More precisely, for all $0\le j\le p+1$, we have that
\begin{equation}\label{ranks}
 t_j=\sum_{\substack{0\le x,y\le m\\x-y\ge -m+j}}c_xc_y
       \ \ge\ (1-w_m)a,
\end{equation}
since any omitted pair satisfies $y\ge m-j+1\ge m-p$.

\subsection*{The duality map for \texorpdfstring{$N'$}{N'}}
Let $N\in\Dbfg(R)$ with $\norm{N}<\infty$ and $H_i(N)=0$ for
$i\notin[0,p]$. Fix a morphism $f\colon N\to N^\dagger$ in $D(R)$
and set
\[
 e_i=h_i(\Cone(f)),\quad q=\norm{Q\otimes_R N},\quad
 X=T\otimes_R N,\quad\text{and}\quad N'=\tau_{\le p}(X).
\]
Then $e_i=0$ for $i>p+1$ and $e_{-j}=h_{p+j}(C\lt N)$ for $j>0$.
In particular, \eqref{start} gives $e_i=0$ for $i\ge0$ and
$e_{-j}=0$ for $1\le j<n-p$ when $N=N_0$ and $f$ is the composite
$N_0\simeq\tau_{\ge0}(N_0^\dagger)\to N_0^\dagger$.
For $N'$ we have the following bounds.

\begin{lemma}\label{step}
There is a map $f'\colon N'\to (N')^\dagger$ such that for all $i\le p+1$ we have
\begin{equation}\label{errors}
 e'_i\le (1+B_{-i-2})q+a\sum_{j=i}^{p+1}e_j,
\end{equation}
where $e'_i:=h_i(\Cone(f'))$. Also, $h_i(X)\le q$ for $i>p$, and for $0\le i\le p+1$ we have
\begin{equation}\label{betti}
 \beta_i^R(N')\ge \sum_{j=0}^i t_j\beta_{i-j}^R(N)
                    -\mathbf 1_{\{i=p+1\}}q,
\end{equation}
with equality for $0\le i\le p$.
\end{lemma}

\begin{proof}
Let $Y$ denote the third term of the triangle obtained by tensoring
\eqref{cuts} with $N$. For all $i\in\Z$ we have
\[
 h_i(Y)=\sum_{l=-m}^{m+1}h_{i+l-1}(Q\otimes_R N)
       \le\sum_{j\in\Z}h_j(Q\otimes_R N)=q.
\]
Since $\sup H(T^*\otimes_R N)\le p$, the long exact sequence in
homology gives that $H_{i+1}(Y)\cong H_i(X)$ for all $i>p$,
whence $h_i(X)\le q$. Form the composite
\[
 g:X\longrightarrow T^*\otimes_R N
       \xrightarrow{\,1_{T^*}\otimes_R f\,} T^*\otimes_R N^\dagger
                   \simeq X^\dagger,
\]
where the last isomorphism follows from tensor--Hom adjunction
since $T$ is perfect. Since $Y$ is a cone of the first map and
$T^*\otimes_R\Cone(f)$ is a cone of the second, the octahedral axiom
gives~a~triangle
\[
 Y\longrightarrow\Cone(g)\longrightarrow T^*\otimes_R\Cone(f)
             \longrightarrow\Sigma Y.
\]
Filtering $T^*\otimes_R\Cone(f)$ by the terms of $T^*$, we obtain
successive quotients isomorphic to $(\Sigma^{-j}\Cone(f))^{\oplus t_j}$
for $j\ge0$. Thus, for all $i\le p+1$, the long exact sequence in
homology~gives~that
\[
 h_i(\Cone(g))\le h_i(Y)+\sum_{j\ge0}t_je_{i+j}
              \le q+a\sum_{j=i}^{p+1}e_j.
\]

Truncate the source of $g$ by setting $V:=\tau_{\ge p+1}(X)$.
Since $\inf H(V)\ge p+1$ and $\sup H(X^\dagger)\le p$, there are no
nonzero morphisms $V\to X^\dagger$ in $D(R)$, so that $g$ factors
through $X\to N'$ by a map $g_0:N'\to X^\dagger$.
The triangle of cones
\[
 \Sigma V\longrightarrow\Cone(g)\longrightarrow\Cone(g_0)
                  \longrightarrow\Sigma^2 V
\]
gives $H_i(\Cone(g_0))\cong H_i(\Cone(g))$ for $i\le p+1$.

Applying $(-)^\dagger$ to the triangle $V\to X\to N'\to\Sigma V$,
we obtain a triangle
\[
 (N')^\dagger\longrightarrow X^\dagger\longrightarrow V^\dagger
       \longrightarrow\Sigma(N')^\dagger,
\]
where $\sup H(V^\dagger)\le-1$ since $\inf H(C)=0$. Thus every map
$N'\to V^\dagger$ is zero, and hence $g_0$ lifts to a map
$f':N'\to(N')^\dagger$. The associated triangle of cones here is
\[
 \Cone(f')\longrightarrow\Cone(g_0)\longrightarrow V^\dagger
                  \longrightarrow\Sigma\Cone(f'),
\]
so $e'_i\le h_i(\Cone(g_0))+h_{i+1}(V^\dagger)$.
Since $h_j(V)=0$ for $j\le p$ and $h_j(V)\le q$ for $j>p$, filtering
by the terms of $P$ gives that
\[
 h_{i+1}(V^\dagger)=h_{p-i-1}(C\lt V)
 \le\sum_{j=0}^{-i-2} c_j h_{p-i-1-j}(V)\le B_{-i-2}q,
\]
which proves \eqref{errors}.

Finally, since $k\otimes_R T$ has zero differential, the sum in
\eqref{betti} is equal to $\beta_i^R(X)$. Since $\inf H(V)\ge p+1$,
applying $k\lt-$ to the triangle $V\to X\to N'\to\Sigma V$ gives
$\beta_i^R(N')=\beta_i^R(X)$ for $i\le p$ and
$\beta_{p+1}^R(X)-\beta_{p+1}^R(N')\le\beta_{p+1}^R(V)\le h_{p+1}(V)\le q$,
which proves \eqref{betti}.
\end{proof}

\subsection*{Choosing the next index}
To estimate $q=\norm{Q\otimes_R N}$, set
\[
 S=S(N)=\max\left\{\norm N,\ \sum_{i=0}^p h_i(C\lt N)\right\}.
\]
Taking $f_i(Z):=h_i(N\lt Z)$ and applying \eqref{filterf} with
$(V,Z)=(U^*,U)$ and $(V,Z)=(U,R)$, respectively, we obtain for
all $i\in\Z$ that
\[
 \begin{aligned}
 h_i(Q\otimes_R N)&\le\sum_{j=0}^m c_j h_{i+j}(U\otimes_R N)
                            \qquad\text{and}\\
 h_i(U\otimes_R N)&\le\sum_{j=0}^m c_j h_{i-j}(N).
 \end{aligned}
\]
Summing the first inequality over all $i$ gives that
$q\le B_m\norm{U\otimes_R N}$. Since $h_{i-j}(N)=0$ whenever
$i\ge m$ and $j<m-p$, summing the second inequality over $i\ge m$
gives that
\[
 \sum_{i\ge m}h_i(U\otimes_R N)
 \le\sum_{j=m-p}^m c_j\norm N=w_m B_m\norm N.
\]
On the other hand, since $P/U$ begins in degree $m+1$ and $H_i(N)=0$
for $i<0$, the inclusion $U\to P$ induces isomorphisms
\[
 H_i(U\otimes_R N)\cong H_i(C\lt N)
\]
for all $i<m$. Thus, recalling that $e_{-j}=h_{p+j}(C\lt N)$
for $j>0$, we obtain that
\[
 \norm{U\otimes_R N}\le S+\sum_{j=1}^{m-p-1}e_{-j}+w_m B_m\norm N.
\]
Dividing by $B_m$, we obtain that
\begin{equation}\label{q}
 \frac qa\le \left(w_m+\frac1{B_m}\right)S+
             \frac1{B_m}\sum_{j=1}^{m-p-1}e_{-j}.
\end{equation}

\begin{samepage}
For $0<\theta<1$ with $w_n\le\theta$, let $m=m(\theta)$ be the
least integer $m\le n$ with $w_m\le\theta$, so that necessarily
$m>p$. By the minimality of $m$, for all $1\le j<m$ we have that
\[
 \theta B_j<w_j B_j=\sum_{i=\max\{0,j-p\}}^j c_i.
\]
Since $c_i$ occurs in the sum on the right precisely when
$i\le j\le i+p$, it follows by summing over $j$ that for all
$0\le v<m(\theta)$ we have that
\begin{equation}\label{first}
 \theta\sum_{j=1}^v B_j\le(p+1)B_v.
\end{equation}
For $p=0$ we may replace the right hand side by $B_v-c_0$, in which
case the resulting inequality is strict whenever $v>0$.

\end{samepage}
\enlargethispage{.85\baselineskip}
\subsection*{Descent on length per generator}
For $p=0$, take $N$ to be a nonzero finite-length module and
let $Y=H_0(C)\otimes_R N$ and $S=\max\{\ell_R(N),\ell_R(Y)\}$. Set
\[
 L=\frac{S}{c_0\mu_R(N)}\qquad\text{and}\qquad \theta=\Theta(L)=2^{\,3-5L}.
\]
Since $\mu_R(Y)=c_0\mu_R(N)$, we have $L\ge1$ and $\theta\le1/4$.

We have chosen $\Theta$ so that
$\Theta(L/2)^2=8\Theta(L)$. Setting $L':=S(N')/(c_0\mu_R(N'))$,
we will show in the proof of Theorem~\ref{main}(1) that
$\Theta(L')^2>5\Theta(L)$, which will allow us to deduce the
bounds in \eqref{in0} for $N'$ from those for $N$.

For any finite-length module $G$, it follows from the definition of $T$ that
\[
 H_0(T\otimes_R G)=
  \bigoplus_l\coker\big(Q_{l+1}\otimes_R G\longrightarrow Q_l\otimes_R G\big).
\]
Let $\partial$ denote the endomorphism of
\[
 \bigoplus_l(Q_l\otimes_R G)\cong G^{\oplus a}
\]
induced by the differential of $Q\otimes_R G$. Since
$H_0(T\otimes_R G)\cong\coker(\partial)$, we have that
\[
 \begin{aligned}
 \ell_R(H_0(T\otimes_R G))&=a\ell_R(G)-\ell_R(\operatorname{im}(\partial))
                           \qquad\text{and}\\
 \norm{Q\otimes_R G}&=a\ell_R(G)-2\ell_R(\operatorname{im}(\partial)),
 \end{aligned}
\]
from which it follows that
\begin{equation}\label{half}
 2\ell_R(H_0(T\otimes_R G))=a\ell_R(G)+\norm{Q\otimes_R G}.
\end{equation}
Set $\bar q:=\norm{Q\otimes_R Y}$. The map $H_0(f)\colon N\to Y^\vee$ has
kernel and cokernel of lengths $e_1$ and $e_0$, respectively.
Factoring this map through its image and tensoring the resulting
short exact sequences with $Q$, we obtain by subadditivity of total
homology length that $\norm{Q\otimes_R Y^\vee}\le q+a(e_0+e_1)$,
where the left hand side is $\bar q$ by Matlis duality and the
isomorphism $Q^*\cong Q$. Since
$H_0(C)\otimes_R N'\cong H_0(T\otimes_R Y)$, applying \eqref{half} twice and
using minimality of $T$ in degree zero gives that
\begin{equation}\label{size}
 aS\le 2 S(N')\le aS+q+a(e_0+e_1)\qquad\text{and}\qquad \mu_R(N')=a\mu_R(N).
\end{equation}
We are now ready to proceed with the proof of Theorem~\ref{main}(1):
\begin{proof}[Proof of Theorem~\ref{main}(1)]
By \eqref{start} we have $S(N_0)=\norm{N_0}$, so that $L_0\ge1$.
As the case $n=0$ is immediate, we may assume $n\ge1$ and suppose
that $c_n/B_n<2\Theta(L_0)$, allowing equality as well if $L_0>1$.
We will show that at each step we may choose $m$ so that the
module $N'$ obtained from $N$ satisfies $L'<17L/32$.

We begin with $N=N_0$, $L=L_0$, $\theta=\Theta(L_0)$, and the
composite $N_0\simeq\tau_{\ge0}(N_0^\dagger)\to N_0^\dagger$
given by \eqref{start}. Taking $m=n$, we have $e_0=e_1=0$ and
$e_{-j}=0$ for $1\le j<m$, so that the sum in \eqref{q} vanishes.
Since $c_n\ge1$, it follows that $q/a\le 2(c_n/B_n)S\le4\theta S$,
where the last inequality is strict if $L=1$. At each subsequent
step we will have $w_n\le\theta$ and take $m=m(\theta)$.

We claim that at each step, including the first, we have
\begin{equation}\label{in0}
 e_0,e_1\le 2\theta^2 S\qquad\text{and}\qquad
 e_{-j}\le 2\theta^2 B_j S\quad\text{for all }1\le j<m.
\end{equation}
These inequalities hold at the first step by the vanishings just
observed. Suppose they hold at a subsequent step. Since $p=0$,
applying \eqref{first} with $v=m-1$ gives
$\theta\sum_{j=1}^{m-1} B_j\le B_{m-1}-c_0$. Thus by \eqref{q}
and \eqref{in0}, and using that $w_m=c_m/B_m$, we have that
\[
 \frac{q}{aS}
 \le w_m+\frac1{B_m}+2\theta\,\frac{B_{m-1}-c_0}{B_m}
 \le 2\theta+(2-4\theta) w_m
 \le 4\theta-4\theta^2 .
\]
Here the second inequality follows from $B_{m-1}=B_m(1-w_m)$
and $(1-2\theta c_0)/B_m\le(1-2\theta) w_m$, since $c_0\ge1$,
$1/B_m\le w_m$, and $\theta\le1/4$, while the last inequality follows
from $w_m\le\theta$. In fact, $q/(aS)<4\theta-4\theta^2$, since
\eqref{first} with right hand side $B_{m-1}-c_0$ is strict for $m>1$, while for $m=1$ we have $q/(aS)\le2\theta$.

In either case $q/a+e_0+e_1\le4\theta S$, so \eqref{size} gives that
\[
  1\le L'\le\psi(L):=\tfrac12(1+4\Theta(L))L,
\]
with the right inequality strict if $L=1$. Since $\psi$ is convex on
$[1,\infty)$ with $\psi(1)=1$ and $\psi(9/5)=153/160<1$, we see
that $1\le L\le9/5$ would force $L'<1$, a contradiction.
It follows that $L>9/5$ and $\theta<1/64$, whence $L'<17L/32$.
As $L\Theta(L)$ decreases for $L\ge9/5$, we have $20L\theta<9/16<2/3$,
so that setting $\theta':=\Theta(L')$ gives that
\[
 \frac{(\theta')^2}{\theta}=2^{3+5L-10L'}
 \ge 2^{3-20L\theta}>2^{7/3}>5,
\]
and thus $\theta'>2\theta$. Since $w_n\le2\theta$ and $w_m\le2\theta$,
we have $w_n<\theta'$ and $m':=m(\theta')\le m$.

It remains to verify \eqref{in0} for $N'$ and the map $f'$ of
Lemma~\ref{step}. Suppose $1\le j<m'$. Since $m'\le m$, the bounds
in \eqref{in0} on $e_{-v}$ hold for all $1\le v\le j$, and applying
\eqref{first} with $\theta'$ in place of $\theta$ gives that
\[
 \sum_{v=1}^j B_v\le B_j/\theta'.
\]
As $1+B_{j-2}\le B_j$, it follows from \eqref{errors} that
\[
 \frac{e'_{-j}}{aSB_j}\le
 \frac{q}{aS}+\frac{e_0+e_1+\sum_{v=1}^j e_{-v}}{SB_j}\le
 4\theta+4\theta^2+\frac{2\theta^2}{\theta'}<5\theta,
\]
where the last inequality follows from the fact that $\theta<1/64$ and
$\theta/\theta'<\theta'/5\le1/20$. For $i=0,1$, \eqref{errors}
gives $e'_i\le q+a(e_0+e_1)\le4\theta aS$. Since
\[
 5\theta aS<(\theta')^2 aS\le2(\theta')^2 S(N')
\]
from \eqref{size}, this proves \eqref{in0} with $N'$, $\theta'$ and $m'$
in place of $N$, $\theta$ and $m$, respectively. We may therefore
repeat the construction to obtain $1\le L_r\le(17/32)^r L_0$
for every $r\ge0$, a contradiction.
\end{proof}

\begin{remark}\label{rem:weak}
The first step is the only one that uses \eqref{start} in part (1).
Suppose $p=0$ and fix $n\ge0$ with $c_i>0$ for $0\le i\le n$.
For a nonzero finite-length module $N$ and any $f:N\to N^\dagger$,
set $L=S(N)/(c_0\mu_R(N))$ and $\theta=\Theta(L)$. If \eqref{in0}
holds with $m=n$, then
$c_n/B_n>\theta$, as otherwise we could start immediately at
$m(\theta)$ and repeat the descent.
\end{remark}

\subsection*{Comparison in degree \texorpdfstring{$p+1$}{p+1}}
To prove Theorem~\ref{main}(2), we will apply Lemma~\ref{obstruction}
with $\lambda=1$ to compare upper and lower bounds on the $(p+1)$st
Betti number of the complex obtained after $s$ iterations of the
construction $N\mapsto N'$. Indeed, since $H_i(N')=0$ for $i>p$,
we have that
\[
 \beta_{p+1}^R(N')\le\nu_p\norm{N'},
\]
while \eqref{ranks} and \eqref{betti} give a lower bound on
$\beta_{p+1}^R(N')$ in terms of the Betti numbers of $N$.
The main difficulty is to control the errors introduced by
truncation at each step.

\begin{proof}[Proof of Theorem~\ref{main}(2)]
Fix $s$ as in the statement and for $0\le r\le s$ set
\[
 \theta_r=\kappa^{\,1-2^{s-r}}\qquad\text{and}\qquad
 A_r=\norm{N_0}\binom{r+p}{p}.
\]
Thus $\theta_{r+1}^2=\kappa\theta_r$, $\theta_s=1$, and
$\theta_r\le1/\kappa$ for $r<s$. Suppose that $w_n\le\theta_0$ and
set $m_r:=m(\theta_r)$ for $0\le r<s$, so that the $m_r$ form a
nonincreasing sequence. For each $0\le r<s$,
let $Q_r$ and $T_r$ denote the complexes $Q$ and $T$ defined in the
subsection ``\hyperref[complementary]{Complementary truncations}'' with $m=m_r$,
and inductively set
\[
 N_{r+1}=\tau_{\le p}(T_r\otimes_R N_r).
\]
Starting with the map $N_0\to N_0^\dagger$ given by \eqref{start},
we use Lemma~\ref{step} to construct the successive duality maps.

Write $a_r=B_{m_r}^2$ and $d_r=\prod_{v<r}a_v$, with $d_0=1$.
To normalize the errors and lengths, set
\[
 e_i^{(r)}=\frac{h_i(\Cone(N_r\to N_r^\dagger))}{d_r},\qquad
 S_r=\frac{S(N_r)}{d_r},\quad\text{and}\quad
 z_r=\frac{\norm{Q_r\otimes_R N_r}}{d_{r+1}} .
\]
For $0\le r\le s$, let $f_i^r(Z):=d_r^{-1}h_i(N_r\lt Z)$.
By construction, $f_i^r(R)=0$ for $i>p$, and for $0\le r<s$,
$Z\in\{R,C\}$ and $0\le i\le p$, we have that
\[
 f_i^{r+1}(Z)=d_{r+1}^{-1} h_i\big(T_r\otimes_R(N_r\lt Z)\big)
                       \le \sum_{j=0}^i f_j^r(Z).
\]
Indeed, the equality follows since the discarded part of
$T_r\otimes_R N_r$ has infimum at least $p+1$, and tensoring with $Z$
preserves this lower bound, while the inequality follows by filtering
by the terms of $T_r$.
The two initial sums through degree $p$ equal $\norm{N_0}$, since
\eqref{start} gives $h_i(C\lt N_0)=h_{p-i}(N_0)$ for $0\le i\le p$.
Applying the partial-sum estimate \eqref{sumbound} to both sequences
therefore gives that
\begin{equation}\label{mass}
                  S_r=\max_{Z=R,C}\sum_{i=0}^p f_i^r(Z)\le A_r .
\end{equation}

We next show by induction on $r$ that, for $0\le r<s$, we have
\begin{equation}\label{state}
 \begin{aligned}
 e_i^{(r)}&\le 2\theta_r^2 A_r &&\text{for }0\le i\le p+1,\\
 e_{-j}^{(r)}&\le 2\theta_r^2 B_j A_r &&\text{for }1\le j<m_r-p,\quad\text{and}\\
 z_r&\le \kappa\theta_r A_r .
 \end{aligned}
\end{equation}
For $r=0$, the first two inequalities follow from \eqref{start}.
Whenever they hold for a given $r$, it follows from \eqref{q} and
\eqref{mass}, since $1/B_{m_r}\le w_{m_r}\le\theta_r$, that
\[
 z_r\le 2\theta_r A_r+
 \frac{2\theta_r^2 A_r}{B_{m_r}}\sum_{j=1}^{m_r-p-1}B_j
 \le \big(2+2(p+1)\big)\theta_r A_r=\kappa\theta_r A_r,
\]
where the second inequality follows from \eqref{first} with
$\theta=\theta_r$ and $v=m_r-p-1$.

Suppose that \eqref{state} holds for $r$ and that $r+1<s$.
Dividing \eqref{errors} by $d_{r+1}=a_rd_r$, we see for $i\le p+1$ that
\[
 e_i^{(r+1)}\le (1+B_{-i-2})z_r+\sum_{v=i}^{p+1}e_v^{(r)}.
\]
If $0\le i\le p+1$, then $B_{-i-2}=0$, so that
$e_i^{(r+1)}\le(\kappa\theta_r+2(p+2)\theta_r^2)A_r
\le2\theta_{r+1}^2 A_r$, since $\theta_{r+1}^2=\kappa\theta_r$.

Now let $1\le j<m_{r+1}-p$. As $m_{r+1}\le m_r$, the second
inequality in \eqref{state} holds for each $e_{-v}^{(r)}$ with
$1\le v\le j$, so that by \eqref{first} with $\theta=\theta_r$ we have
$\sum_{v=1}^j e_{-v}^{(r)}\le 2\theta_r^2 A_r\sum_{v=1}^j B_v
\le2(p+1)\theta_r B_j A_r$. Thus, since $1+B_{j-2}\le B_j$, we have
\[
 \frac{e_{-j}^{(r+1)}}{B_j A_r}
 \le \kappa\theta_r+2(p+2)\theta_r^2+2(p+1)\theta_r
 \le 2\kappa\theta_r=2\theta_{r+1}^2,
\]
where the last inequality follows as $\kappa\theta_r\le1$.
As $A_r\le A_{r+1}$, this proves the first two inequalities in
\eqref{state} for $r+1$, and thus completes the induction.

Since $f_i^r(k)=\beta_i^R(N_r)/d_r$, it follows from \eqref{betti}
and \eqref{ranks} that the second inequality of \eqref{convolve}
holds with $\lambda=1$ and the indicated $\theta_r,z_r$.
Since $\theta_{s-1}=1/\kappa$ and $\theta_{r-1}/\theta_r=\theta_r/\kappa\le1/4$
for $1\le r<s$, we have $\sum_{r<s}\theta_r\le4/(3\kappa)\le1/3$. Thus
\[
 \prod_{r<s}(1-\theta_r)\ge\frac23\qquad\text{and}\qquad
 \sum_{r<s}z_r\le \kappa A_s\sum_{r<s}\theta_r\le\frac43 A_s .
\]
Now $f_0^0(k)=u$, so Lemma~\ref{obstruction} gives that
\[
      \frac23u\binom{s+p}{p+1}\le
                   \left(\nu_p+\frac43\right)A_s .
\]
Since $\binom{s+p}{p+1}/\binom{s+p}{p}=s/(p+1)$, division by $A_s$
gives $su/((p+1)\norm{N_0})\le(3\nu_p+4)/2\le2(\nu_p+1)$,
which contradicts the choice of $s$.
\end{proof}

\section{Semidualizing complexes and Bass numbers}\label{semi}

We recall that $C\in\Dbfg(R)$ is said to be \emph{semidualizing}
if the homothety morphism $R\to\RHom(C,C)$ is an isomorphism in
$D(R)$. We say $C$ is \emph{normalized} if $\inf H(C)=0$.
In particular, a finitely generated $R$-module $C$ is semidualizing
if and only if the natural map $R\to\Hom_R(C,C)$ is an isomorphism
and $\Ext_R^i(C,C)=0$ for all $i>0$.
For background on semidualizing modules and complexes, we refer
the reader to \cite[Sections~1 and~2]{SW}.

As we will see, if $C\in\Dbfg(R)$ is normalized and
semidualizing, then for all $n\ge0$ we have
\[
                         \beta_n^R(C)\le b_n,
\]
with equality when $C$ is dualizing. Thus, even knowing that the
Bass numbers of $R$ grow exponentially, it is not clear that the
Betti numbers of $C$ must do so whenever $C\not\simeq R$.
In \cite[Question~4.5]{SW}, Sather-Wagstaff asks, among other
things, whether in this case the Betti numbers of $C$ must be
unbounded, whether they can be bounded above by a polynomial in
$n$, and whether they must grow exponentially.

\pagebreak[4]
\begin{samepage}
\begin{theorem}\label{semigrowth}
There is a constant $\delta_R>0$ depending only on $R$ with the
following property: Let $C\in\Dbfg(R)$ be normalized and semidualizing
with $C\not\simeq R$. Set $c_n:=\beta_n^R(C)$, $B_n:=\sum_{i=0}^n c_i$,
and $\lambda:=\curv_R(C)$. For all $n\ge0$, we have
\[
     \frac{c_n}{B_n}>\delta_R.
\]
If $R$ is Cohen--Macaulay of multiplicity $e$, then for all $n\ge0$
we have the sharper bound
\[
     \frac{c_n}{B_n}>2^{\,4-5e/c_0}.
\]
In all cases $1<\lambda<\infty$ and
\[
     \lim_{n\to\infty}c_n^{1/n}=\lambda.
\]
In fact, there exists a constant $a>0$ depending on $C$ such that
for all $n\ge0$ we have
\[
     c_n\ge a\lambda^n.
\]
\end{theorem}
\end{samepage}

The first inequality gives $c_n>\delta_R c_0(1-\delta_R)^{-n}$, so
that the exponential rate in this lower bound is independent of $C$.
In particular, Theorem~\ref{semigrowth} answers parts (c), (d), and
(e) of Sather-Wagstaff's Question~4.5 in \cite{SW}.

By Nasseh and Sather-Wagstaff \cite[Theorem~A]{NSW}, there are only finitely many isomorphism classes of normalized
semidualizing complexes in $D(R)$, so one can also choose a common
coefficient $a$ in the bound $c_n\ge a(\curv_R(C))^n$ by taking a
minimum. Our proof of Theorem~\ref{semigrowth} is independent of this finiteness
result. Moreover, \eqref{uniform} gives $\delta_R$ explicitly
in terms of $p=\dim(R)-\depth(R)$, the Bass numbers $b_0,\ldots,b_p$,
the Betti numbers $\beta_1^R(k),\ldots,\beta_{p+1}^R(k)$ and a
Koszul complex on a system of parameters.

For the remainder of this section we retain the notation of
Theorem~\ref{semigrowth}. Let $K$ be as in Section~\ref{neighbors-section}
and set $p:=\dim(R)-\depth(R)$. We show that with this choice of $p$
we may apply Theorem~\ref{main} for every $n\ge0$ and every such $C$.

\subsection*{The auxiliary complex}
Let $P$ be a minimal free resolution of $C$. Since $C$ is normalized
and $C\not\simeq R$, it follows from \cite[Lemma~3.2]{SW} that
$c_i>0$ for all $i\ge0$.

Now, adjunction gives that
\[
 \RHom(k,R)\simeq\RHom(k\lt C,C)
       \simeq\prod_{i\ge0}\Sigma^{-i}\RHom(k,C)^{\oplus c_i}.
\]
Since $c_0>0$, comparison of the top degrees gives
$\sup H(\RHom(k,C))=-d$. In degree $-d-i$, the factor indexed by $i$
contributes $c_i$ copies of the nonzero vector space $\Ext_R^d(k,C)$,
whence $c_i\le b_i$ for every $i$.

Let $Z\in\{R,C\}$. For any $0\not\simeq X\in\Dbfg(R)$, truncating
$X$ just below degree $\sup H(X)$ shows that
$H_i(\RHom(k,X))=0$ for $i>\sup H(X)$, and that
\[
 H_{\sup H(X)}(\RHom(k,X))\cong\Hom_R\big(k,H_{\sup H(X)}(X)\big).
\]
For $X=K\lt Z$, the right side is nonzero, since the homology of
$K\lt Z$ is nonzero and has finite length.
Since $K$ is perfect, it follows that
\[
 \begin{aligned}
 \sup H(K\lt Z)
 &=\sup H(\RHom(k,K\lt Z))\\
 &=\sup H(K\lt\RHom(k,Z))\\
 &=\dim(R)+\sup H(\RHom(k,Z))=p.
 \end{aligned}
\]
For the last equality, note that the parameters act trivially on
the complex of $k$-vector spaces representing $\RHom(k,Z)$.
Taking $Z=R$ and using that $\rank_R(K_{\dim(R)})=1$, we also obtain
$\soc_R(H_p(K))\cong\Ext_R^d(k,R)$.

It follows that $K,K^\dagger\in\Dbfg(R)$, and that $H_i(K)=H_i(K^\dagger)=0$
for $i\notin[0,p]$.
Since $K$ is perfect, Matlis duality and Hom--tensor adjunction give that
\[
 K^{\dagger\dagger}\simeq\RHom(C,(C\lt K)^{\vee\vee})
            \simeq\RHom(C,C\lt K)\simeq K.
\]
Take $N_0:=K\oplus K^\dagger$ and set $u:=\beta_0^R(N_0)$. Then
\[
 N_0^\dagger\simeq N_0\qquad\text{and}\qquad
 \frac{\norm{N_0}}{u}\le
 \Lambda_R:=\left(1+\sum_{i=0}^p b_i\right)\norm K.
\]
Indeed, $u\ge1$, and filtering $C\lt K$ by $P$ gives
$\norm{K^\dagger}=\norm{C\lt K}\le(\sum_{i=0}^p c_i)\norm K$.
In particular, \eqref{start} holds for every $n$, since
$N_0^\dagger\simeq N_0$ has homology concentrated in $[0,p]$,
and since we have
$H_j(C\lt N_0)^\vee\cong H_{p-j}(N_0^\dagger)=0$ for $j>p$.

\enlargethispage{.9\baselineskip}
\subsection*{A uniform constant}
Let $W$ be the finite-length quotient of $\coker(\partial^K_{p+1})$
chosen in the proof of Lemma~\ref{neighbors} and set
\[
 \rho_0=\ell_R(W),\qquad
 s=\lfloor 2(p+1)(\nu_p+1)\Lambda_R\rfloor+1,\quad\text{and}\quad \kappa=2p+4,
\]
and note that all these choices can be made before specifying $C$.

We now proceed with the proof of Theorem~\ref{semigrowth}:

\begin{proof}[Proof of Theorem~\ref{semigrowth}]
As $\sup H(K\otimes_R C)=\sup H(K)=p$, the refined lower bound in
Lemma~\ref{neighbors} gives $c_j\le\ell_R(W)c_{j+1}$ for $j>0$.
Since $H_p(K)$ embeds in $W$, we also have
\[
 c_0\le b_0=\dim_k\soc_R(H_p(K))\le\ell_R(W)\le\rho_0 c_1.
\]
Since we now have that $c_{n-i}\le\rho_0^i c_n$ for $0\le i\le\min\{n,p\}$,
it follows by summing over $i$ and applying Theorem~\ref{main}(2) that
\begin{equation}\label{uniform}
 \frac{c_n}{B_n}\ge\frac{w_n}{1+\rho_0+\cdots+\rho_0^p}
       >\frac{\kappa^{\,1-2^s}}{1+\rho_0+\cdots+\rho_0^p}=:\delta_R .
\end{equation}
In particular $c_n>\delta_R c_0(1-\delta_R)^{-n}$, so
$\lambda=\curv_R(C)>1$.

Suppose now that $R$ is Cohen--Macaulay of multiplicity $e$.
By the flat base change $R\to R[X]_{\m R[X]}$, which preserves
multiplicity, Betti numbers and the semidualizing property, we may
assume that $k$ is infinite. Let $J$ be a minimal reduction of $\m$.
Then $J$ is generated by a regular sequence and we have $\ell_R(R/J)=e$. Taking $K$ on this choice of parameters,
we have $K\simeq R/J$ and that $K\otimes_R C$ has homology only in
degree zero, so it follows that
\[
       N_0\simeq (R/J)\oplus\big(H_0(C)/JH_0(C)\big)^\vee.
\]
Since $N_0$ is a module over $R/J$, we have
$\norm{N_0}=\ell_R(N_0)\le e\mu_R(N_0)=eu$, and so $L_0\le e/c_0$.
Moreover, $c_0\le b_0=\dim_k\soc_R(R/J)<e$, as otherwise $R/J$ would
be a field, in which case $R$ would be regular and $C$ would have
a finite free resolution. Part (1) of Theorem~\ref{main}
therefore gives that
\[
                         c_n/B_n>2^{\,4-5e/c_0}.
\]
When $L_0=1$ the non-strict bound $1/2$ already suffices.

Returning to the general case, fix $j>\sup H(C)$ and set
$M':=\Omega_R^j(C)$. Then for all $i\ge0$ we have
$\beta_i^R(M')=c_{j+i}>0$, so that
$\lambda=\curv_R(M')<\infty$ by \cite[Remark~4.2.3(5)]{Av}.
By Theorem~\ref{B} we have $c_{j+i}^{1/i}\to\lambda$ and
$c_{j+i}\ge a'\lambda^i$, from which it follows that
$c_n^{1/n}\to\lambda$ and that we may take
$a=\min\{a'\lambda^{-j},\min_{0\le i<j}c_i\lambda^{-i}\}>0$
in the desired lower bound.
\end{proof}

\begin{proof}[Proof of Theorem~\ref{A}]
Passing to the completion, we may suppose that $R$ is complete, so that $R$ admits a normalized dualizing complex $C$. Then in particular, $C$ is semidualizing with $C\not\simeq R$, and
$\sup H(C)=\dim(R)-d$. For all $n\ge0$, the Bass series identity \cite[Fact~2.8]{SW} gives that
\[
   \beta_n^{R}(C)=
   \dim_k\Ext_{R}^{d+n}(k,R)=b_n,
\]
so that the result follows by applying Theorem~\ref{semigrowth}. Note that the parameters and $W$ in \eqref{uniform}
work unchanged after completion, since flat base change preserves
$H_p(K)\hookrightarrow W$ and the lengths of finite-length modules.
In the Cohen--Macaulay case $c_0=b_0=t$ and completion preserves
$e$, giving \eqref{explicit}.
\end{proof}

\enlargethispage{.85\baselineskip}
\section{Repeated factors of the same curvature}\label{factors}

\looseness=-1 In \cite[Lemma~3.3 and Theorem~3.5]{SW}, Sather-Wagstaff uses a
factorization due to Gerko \cite[Corollary~3.3]{G} to show that if
$R$ admits a chain of semidualizing complexes of length $s\ge1$,
then the Bass numbers of $R$ are bounded below by a polynomial of
degree $s-1$. We observe that combining this approach with
Theorem~\ref{semigrowth} allows us to refine the exponential lower
bound in Theorem~\ref{A}.

For instance, let $C,D\in\Dbfg(R)$ be normalized with $C$ semidualizing
and $D$ dualizing. Setting $C':=\RHom(C,D)$, we have that $C'$ is
semidualizing and $D\simeq C\lt C'$ (see \cite[Facts~2.25--2.27]{SW}).
Since $\inf H(C')=\inf H(D)-\inf H(C)=0$, for all $n\ge0$ we have that
\[
 b_n=\sum_{i=0}^n\beta_i^R(C)\beta_{n-i}^R(C').
\]
If $\curv_R(C)=\curv_R(C')=\lambda>1$, then by
Theorem~\ref{semigrowth} each summand is bounded below by $a\lambda^n$
for some fixed $a>0$, so that $b_n\ge a(n+1)\lambda^n$. More
generally, we have the following.

\begin{samepage}
\begin{corollary}\label{factor}
Let $D\in\Dbfg(R)$ be a normalized dualizing complex.
Suppose that $D$ admits a factorization $D\simeq C_1\lt\cdots\lt C_s$ with $s\ge1$ and with
each $C_i\in\Dbfg(R)$ normalized and semidualizing with $C_i\not\simeq R$.
Set $\lambda:=\max_i\curv_R(C_i)$ and let $w$ be the number of
factors attaining this maximum. Then
\[
     \lim_{n\to\infty}b_n^{1/n}=\lambda.
\]
Moreover, there exists a constant $a>0$ depending only on $R$ and
the factorization such that for all $n\ge0$ we have
\[
     b_n\ge a\binom{n+w-1}{w-1}\lambda^n.
\]
\end{corollary}
\end{samepage}
\begin{proof}
As in the proof of Theorem~\ref{A}, we have $b_n=\beta_n^R(D)$
by \cite[Fact~2.8]{SW}.
Since tensoring minimal free resolutions of the factors gives a
minimal free resolution of $D$, the series $\sum_{n\ge0}b_nz^n$ is
the product of the series $P_{C_i}^R(z)=\sum_{n\ge0}\beta_n^R(C_i)z^n$.
As each factor has nonnegative coefficients and positive constant
term, the radius of convergence of this product is $1/\lambda$,
so that $\limsup_{n\to\infty}b_n^{1/n}=\nobreak\lambda$.

Reorder the factors so that the first $w$ have curvature $\lambda$.
For $1\le i\le w$, Theorem~\ref{semigrowth} gives $a_i>0$ such that
$\beta_j^R(C_i)\ge a_i\lambda^j$ for every $j\ge0$.
Taking the constant terms from the remaining factors gives that
\[
 b_n\ge
 \left(\prod_{i=w+1}^s\beta_0^R(C_i)\right)
 \sum_{\substack{j_1+\cdots+j_w=n\\ j_1,\ldots,j_w\ge0}}
     \prod_{i=1}^w (a_i\lambda^{j_i})
 =a\binom{n+w-1}{w-1}\lambda^n,
\]
where $a=(\prod_{i=1}^w a_i)(\prod_{i=w+1}^s\beta_0^R(C_i))>0$.
Taking $n$th roots in the preceding inequality gives
$\liminf_{n\to\infty}b_n^{1/n}\ge\lambda$, which completes the proof.
\end{proof}

We conclude with an example which shows that the exponent $w-1$
in Corollary~\ref{factor} is sharp and, for $w\ge2$, gives a negative
answer to \cite[Problem~4.3.9]{Av} even when the consecutive ratios
of Betti numbers converge.

\begin{example}\label{ex:tensor}
Let $A=k[x_1,\ldots,x_v]/(x_1,\ldots,x_v)^2$ with $v\ge2$,
and form $R=A^{\otimes_k w}$ for $w\ge1$.
The canonical module $E=\Hom_k(A,k)$ of $A$ has $v$ generators
and its first syzygy is contained in $\m_A A^{\oplus v}$, where
$\m_A=(x_1,\ldots,x_v)A$. Since $\m_A^2=0$, this syzygy is a
$k$-vector space of dimension $v(v+1)-(v+1)=v^2-1$, and as
$\m_A\cong k^{\oplus v}$ we have $P_k^A(z)=1/(1-vz)$. It follows that
\[
           P_E^A(z)=v+\frac{(v^2-1)z}{1-vz}=\frac{v-z}{1-vz}.
\]
Replacing one copy of $A$ in the tensor product by $E$ gives a
semidualizing $R$-module by flat base change. The derived tensor
product over $R$ of the $w$ modules obtained in this manner is
$E^{\otimes_k w}\cong\Hom_k(R,k)\cong\omega_R$, as one sees by
extending a free resolution in each tensor factor. Consequently
\[
 \sum_{n\ge0}b_n z^n=\left(\frac{v-z}{1-vz}\right)^w\qquad\text{and}\qquad
 b_n\sim \frac{(v-v^{-1})^w}{(w-1)!}\, n^{w-1} v^n.
\]
Indeed, expanding $(v-z)^w$ in powers of $1-vz$ gives the
constant term $(v-v^{-1})^w$, and
$[z^n](1-vz)^{-w}=\binom{n+w-1}{w-1}v^n$.

Since each factor has curvature $v$, the exponent $w-1$ in
Corollary~\ref{factor} is sharp for every $w\ge1$.
Jorgensen and Leuschke give the description of the canonical module
and the product formula used here in \cite[Proposition~3.2]{JL}
and use factors of different curvatures in \cite[Example~3.3]{JL}
to show that the canonical module need not have extremal growth.

Tensoring $w$ copies of the minimal $A$-free
resolution of $k$ over the field $k$ gives that
\[
 P_k^R(z)=\frac{1}{(1-vz)^w},\qquad
 \beta_n^R(k)=\binom{n+w-1}{w-1}v^n,\quad\text{and}\quad
 \frac{\beta_{n+1}^R(k)}{\beta_n^R(k)}=v\frac{n+w}{n+1}.
\]
Consequently, for $w\ge2$ and for each $M\in\{k,\omega_R\}$ one has
\[
 \lim_{n\to\infty}\frac{\beta_{n+1}^R(M)}{\beta_n^R(M)}
   =\curv_R(M)=v\qquad\text{and}\qquad
 \lim_{n\to\infty}\frac{\beta_n^R(M)}{v^n}=\infty .
\]
These examples therefore satisfy the ratio limit in
\cite[Problem~4.3.6]{Av} and give a negative answer to
\cite[Problem~4.3.9]{Av}. Since $R$ is standard graded and both
modules are graded, they also give a negative answer to the
graded formulation in \cite[Problem~11.11]{PS} with the
interpretation of curvature given in the introduction.
\end{example}

\vspace{.2in}

\section*{AI Use Disclosure}
Various AI models were used in the preparation of this work for ideation, drafting, and proofreading. The author takes responsibility for all content.

\end{document}